\documentclass[reqno,12pt]{amsart}

\usepackage[a4paper,margin=1in]{geometry}
\usepackage[T1]{fontenc}
\usepackage{lmodern}
\usepackage{microtype}
\usepackage{bm}
\usepackage{amsmath,amssymb,amsthm,mathtools}
\usepackage{enumitem}
\usepackage{xcolor}
\usepackage{hyperref}

\definecolor{navy}{HTML}{173B57}
\definecolor{linkblue}{HTML}{245B7A}
\hypersetup{
  colorlinks=true,
  linkcolor=linkblue,
  citecolor=linkblue,
  urlcolor=linkblue,
  pdftitle={Proof of the Weighted Permanent Conjecture},
  pdfauthor={Hehui Wu and Ningyuan Yang},
  pdfsubject={Permanents and coefficients of products of linear forms}
}

\newtheorem{theorem}{Theorem}[section]
\newtheorem{lemma}[theorem]{Lemma}
\newtheorem{proposition}[theorem]{Proposition}

\newtheorem{conjecture}[theorem]{Conjecture}
\theoremstyle{definition}

\DeclareMathOperator{\perm}{perm}
\DeclareMathOperator{\CT}{CT}
\DeclareMathOperator{\spa}{span}

\DeclareMathOperator{\perrank}{perrank}
\newcommand{\dd}{\mathrm d}
\newcommand{\K}{\mathbb K}
\newcommand{\cA}{\mathcal A}
\newcommand{\cB}{\mathcal B}

\begin{document}

\title{Proof of the Weighted Permanent Conjecture}

\author[H. Wu]{Hehui Wu}
\address{Shanghai Center for Mathematical Sciences, Fudan University,
Shanghai, China}
\email{hhwu@fudan.edu.cn}

\author[N. Yang]{Ningyuan Yang}
\address{School of Mathematical Sciences, Fudan University, Shanghai, China}
\email{nyyang23@m.fudan.edu.cn}

\begin{abstract}
We prove that an $r\times n$ matrix over a field of characteristic
zero contains an $r\times r$ submatrix with nonzero permanent if,
for every $1\leq k\leq r$, any $k$ rows together have nonzero entries
in at least $2k-1$ columns. Furthermore, it is extended to a weighted version conjectured by Yu. This proves a conjecture of Saxton and
implies the permanent conjecture of Kahn and Tarsi in characteristic
zero. The proof of the main theorem was found by GPT-6.2 Astra.
\end{abstract}

\maketitle

\section{Introduction}\label{sec:introduction}

The Combinatorial Nullstellensatz \cite[Theorem 1.2]{Alon} is a powerful tool in combinatorics, providing a framework to prove the existence of solutions to combinatorial problems by leveraging polynomial properties. Assume $\mathbb K$ is a field and $f(x_1, \ldots, x_n) \in \K[x_1,\dots,x_n]$ is a polynomial. For $c=(c_1,\dots,c_n)$ we denote $[x^c]f$  the coefficient of the term $x_1^{c_1}\dots x_n^{c_n}$ in the expansion of $f$. 

\begin{theorem}[Combinatorial Nullstellensatz]\label{thm:cn}
	Let $\K$ be a field and $f(x_1, \ldots, x_n) \in \K[x_1,\dots,x_n]$ be a polynomial. If $x^c$ is a highest degree non-vanishing term in $f$ with 
	\[
	[x^c]f\neq 0,
	\]
	then for any $S_1,\dots,S_n\subseteq \K$ with $|S_i|>c_i$, there exists $s_i\in S_i,1\leq i\leq n$ such that
	\[
	f(s_1,\dots,s_n) \neq 0.
	\]
\end{theorem}

To apply Combinatorial Nullstellensatz to a combinatorial problem, we associate to the problem a polynomial $f$ so that a solution to the problem corresponds to a non-zero point $(s_1, \ldots, s_n)$ of $f$. Thus to show the existence of a solution to the problem, it suffices to show that for some given  positive integers $d_1,d_2,\dots,d_n$,  there exists a term
\[
x_1^{c_1}\dots x_n^{c_n},\quad c_i < d_i,\quad c_1+\dots+c_n=\deg f,
\]
such that
\[
[x_1^{c_1}\dots x_n^{c_n}]f\neq 0.
\]
Finding such a monomial is often the main difficulty in applying the Combinatorial Nullstellensatz. Our results give a sufficient condition when the polynomial is a product of linear forms. Throughout the rest of the paper, \(\mathbb K\) denotes a field of characteristic zero. 

\begin{theorem}\label{thm:one-less}
Let $L_1,\ldots,L_r$ be linear forms in $x_1,\ldots,x_n$ over $\K$.
For $S\subseteq\{1,\ldots,r\}$, let $N(S)$ be the set of all $j$ such
that $x_j$ occurs in some $L_i$ with $i\in S$. Let $p_1,\ldots,p_r$ be positive integers and $c_1,\ldots,c_n$
nonnegative integers. Suppose that for every $S\subseteq \{1,\ldots,r\}$,
\[
  \sum_{j\in N(S)}c_j\geq\sum_{i\in S}(p_i+1)-1.
\]
Then $[x^\alpha]\prod_{i=1}^rL_i^{p_i}\ne0$ for some $\alpha$ with $0\leq\alpha_j\leq c_j$ for each $j$.
\end{theorem}

The theorem is relevant to the permanent conjectures. Let $A=(a_{ij})$ be an $r\times n$ matrix. If $n=r$, write
$\perm A=\sum_{\sigma\in S_r}\prod_{i=1}^r a_{i,\sigma(i)}$. For an $r\times n$ matrix $(a_{ij})$, the permanent of the submatrix
on columns $j_1<\cdots<j_r$ is the coefficient of $x_{j_1}\cdots x_{j_r}$
in $\prod_{i=1}^r(\sum_{j=1}^n a_{ij}x_j)$.
The permanent rank of a matrix $A$, denoted by $\perrank(A)$, is the largest integer $r$ such that $A$ contains an $r\times r$ submatrix with non-zero permanent.

Kahn and Tarsi conjectured that in any field, if $A$ is invertible, $\perrank[A~A]=n$
(see \cite[Conjecture~3.3]{DeVos} and \cite[Conjecture~A2]{Yu}).
Tarsi further conjectured that for fields with characteristic 0, it suffices for all diagonal entries
of $A$ to be nonzero~\cite[Conjecture~L6]{Yu}.

By setting $c_j=p_i=1$ for all $i,j$ in Theorem \ref{thm:one-less}, we derive the following theorem, which resolves Saxton's
conjecture~\cite{Saxton} and implies the above conjectures in fields with characteristic 0.

\begin{theorem}\label{thm:permanent}
Let $A$ be an $r\times n$ matrix over $\K$. Suppose that for each
$1\leq k\leq r$, every $k\times n$ submatrix of $A$ has at least
$2k-1$ nonzero columns. Then $\perrank(A)=r$, i.e. $A$ contains an $r\times r$ submatrix
with nonzero permanent.
\end{theorem}

More generally, Theorem \ref{thm:one-less} is equivalent to Yu's
weighted conjecture~\cite[Conjecture~L7.3]{Yu}, by replacing each
$x_j$ with a sum of $c_j$ new variables.
Davis~\cite{Davis} has also posted an independent proof of Yu's weighted
conjecture, deriving the two-block conjecture of Yu and the
doubled-matrix conjecture of Tarsi.  They use sheaf cohomology on a compactification of
a hyperplane arrangement complement and integration over a torus,
whereas our proof uses only elementary operations and is self-contained.

The following statement is a direct corollary of Theorems \ref{thm:cn} and \ref{thm:one-less}.

\begin{proposition}\label{prop:list-choice}
Under the hypotheses of Theorem~\ref{thm:one-less}, let
$X_j,F_i\subseteq\K$ have sizes $c_j+1$ and $p_i$, respectively.
Then there exist
\[
  x_j\in X_j\quad(1\leq j\leq n)
  \qquad\text{such that}\qquad
  L_i(x)\notin F_i\quad(1\leq i\leq r).
\]
\end{proposition}

Indeed, the theorems guarantee that the product of $L_i(x)-b$ through all $i$ and $b\in F_i$ is nonzero for some $x_j\in X_j$.

Here we highlight two applications of our results to graph theory. Saxton~\cite[pp.~973--974]{Saxton} observed that his permanent
conjecture implies the 1-2-3 conjecture. In fact, his argument,
together with the algebraic criterion of Bartnicki, Grytczuk
and Niwczyk~\cite[Section~2]{BGN}, yields the list version
as well. In particular, Theorem~\ref{thm:one-less} confirms the following conjecture
of Wong and Zhu~\cite{WongZhu} on $(1,3)$-total weight choosability.

\begin{theorem}[List 1-2-3 Conjecture]\label{cor:list-123}
Let $G$ be a finite simple graph without isolated edges. Give each
vertex $v$ a real weight $b_v$ and each edge $e$ a list $X_e$ of
three distinct real numbers. Then one can choose $x_e\in X_e$ for
each edge so that the sums $b_v+\sum_{e\ni v}x_e$ are distinct at
adjacent vertices.
\end{theorem}

Taking all $b_v=0$ gives the list 1-2-3 conjecture of Bartnicki,
Grytczuk and Niwczyk~\cite{BGN}. If in addition every list is
$\{1,2,3\}$, we recover the original 1-2-3 conjecture of
Karo\'nski, \L uczak and Thomason~\cite{KLT}, proved by
Keusch~\cite{Keusch}.

Using Theorem~\ref{thm:permanent}, Koutsoutis and
Koutsoutis~\cite[Theorem~3.4]{KoutsoutisKoutsoutis} obtained a more
general result for hypergraphs which implies Theorem~\ref{cor:list-123}.
Proofs of Theorems~\ref{thm:one-less} and~\ref{cor:list-123} also
appear in a recent note by Claude~\cite[Corollary~4.2(a) and
Theorem~1.1, respectively]{ClaudePermanent}.

Proposition~\ref{prop:list-choice} also gives a short proof of the following
result on list-avoiding orientations.

\begin{theorem}[List-Avoiding Orientation Conjecture]\label{cor:list-orientation}
Let $G$ be a finite loopless multigraph and let $F(v)$ be a set of
forbidden outdegrees at each vertex $v$. Suppose that $G$ has an
orientation $D$ such that $|F(v)|\leq d_D^+(v)$ for every $v$, with
equality for at most one vertex. Then $G$ has an orientation $D'$
such that $d_{D'}^+(v)\notin F(v)$ for every $v$.
\end{theorem}

The case of strict inequality at every vertex was conjectured by
Akbari et al.~\cite{Akbari} (see also~\cite[Conjecture~1.2]{Bradshaw})
and proved by Deng and Zhu~\cite[Corollary~4]{DengZhu}.
We prove Theorem \ref{cor:list-orientation} in Section~\ref{sec:strengthening}.

\subsection{Outline}\label{subsec:outline}

We first prove the following slightly weaker form of Theorem \ref{thm:one-less}.

\begin{theorem}\label{thm:coefficient}
Suppose that for every $S\subseteq \{1,\ldots,r\}$,
\[
  \sum_{j\in N(S)}c_j\geq\sum_{i\in S}(p_i+1).
\]
Then $[x^\alpha]\prod_{i=1}^rL_i^{p_i}\ne0$ for some $\alpha$ with $0\leq\alpha_j\leq c_j$ for each $j$.
\end{theorem}

Write $P=\prod_{i=1}^r L_i^{p_i}$ and
$x^c=\prod_{j=1}^n x_j^{c_j}$. By Hall's theorem, we can match
$p_i+1$ copies of each $L_i$ to distinct copies of variables
occurring in it, using at most $c_j$ copies of each $x_j$.
Reducing each $c_j$ to the number of copies used, we obtain
$\sum_j c_j=\sum_i(p_i+1)$.
Our goal is to find a homogeneous polynomial $H$ of degree $r$
such that
\[
  1=\CT\left(\frac{PH}{x^c}\right)
   =[x^c](PH)
   =\sum_{0\leq\alpha\leq c}[x^\alpha]P\,[x^{c-\alpha}]H,
\]
where $\CT$ denotes the constant term. This immediately implies
Theorem~\ref{thm:coefficient}.

In Section~\ref{sec:forms}, we reduce the above constant term
identity to an identity of differential forms
(Theorem~\ref{thm:exact-form}).
Our main tools are a logarithmic decomposition theorem
(Theorem~\ref{thm:log-decomposition}) and a theorem on polynomial
primitives (Theorem~\ref{thm:polynomial-primitives}), which we
establish in Section~\ref{sec:parameters} and apply in
Section~\ref{sec:exchange} to complete the proof.
These results are closely related to the theory of hyperplane
arrangements and twisted de Rham cohomology, and we give
elementary proofs.

In Section~\ref{sec:strengthening}, we show that Theorem~\ref{thm:coefficient} directly implies Theorem~\ref{thm:one-less}, and provide short proofs for both the List 1-2-3 Conjecture (Theorem \ref{cor:list-123}) and the List-Avoiding Orientation Conjecture (Theorem \ref{cor:list-orientation}).

\subsection*{AI disclosure} On December 5th 2026, GPT-6.2 Astra first gave us a short algebraic geometric proof via logarithmic de Rham cohomology, and then a longer but more elementary algebraic proof. The authors verified the proof and drafted the manuscript, and then polished the paper with the help of GPT-6.3 Astra.

\section{Differential forms}\label{sec:forms}

Let $L_i,p_i,c_j$ be as in Theorem~\ref{thm:coefficient} and
retain the notation $P=\prod_{i=1}^r L_i^{p_i}$. Write
$L_i=\sum_{j=1}^n a_{ij}x_j$ and
\[
  c=(c_1,\ldots,c_n),\qquad
  E=\prod_{i=1}^r L_i,\qquad M=x_1\cdots x_n.
\]

To justify the matching in the introduction, join each of the
$p_i+1$ copies of $L_i$ to all $c_j$ copies of $x_j$ whenever
$a_{ij}\ne0$. Any nonempty set of linear form copies with index set $S$
has size at most $\sum_{i\in S}(p_i+1)$ and exactly
$\sum_{j\in N(S)}c_j$ neighbours. Thus Hall's theorem~\cite{Hall}
gives a matching covering all form copies.

Fix such a matching and let $c_j$ now denote the number of matched
copies of $x_j$. It suffices to prove the theorem with these
smaller bounds. Write
\[
  N=\sum_{i=1}^r(p_i+1)=\sum_{j=1}^n c_j,\qquad
  g=\frac{EP}{x^c}.
\]

\subsection{Differentiation and deletion}\label{subsec:operators}

Let $\Omega^k$ be the vector space of rational $k$-forms in
$x_1,\ldots,x_n$ over $\K(x_1,\ldots,x_n)$. Its elements are sums
of terms
\[
  f\,\dd x_{i_1}\wedge\cdots\wedge\dd x_{i_k},
  \qquad f\in\K(x_1,\ldots,x_n),\quad i_1<\cdots<i_k.
\]
The wedge product is bilinear and associative, and interchanging
two adjacent one-forms changes the sign. The empty product is $1$, and $\Omega^0=\K(x_1,\ldots,x_n)$. Denote $\Omega^k=0$ for $k<0$.

The exterior derivative $\dd:\Omega^k\to\Omega^{k+1}$ and the
deletion operator $\iota:\Omega^k\to\Omega^{k-1}$ are $\K$-linear
and defined as follows. For every rational function $f$, set
\[
  \dd f=\sum_{i=1}^n\frac{\partial f}{\partial x_i}\,\dd x_i,
  \qquad \iota f=0.
\]
For $k\geq1$, set
\[
\begin{aligned}
  \dd(f\,\dd x_{i_1}\wedge\cdots\wedge\dd x_{i_k})
  &=\dd f\wedge\dd x_{i_1}\wedge\cdots\wedge\dd x_{i_k},\\
  \iota(f\,\dd x_{i_1}\wedge\cdots\wedge\dd x_{i_k})
  &=f\sum_{j=1}^k(-1)^{j-1}x_{i_j}
  \,\dd x_{i_1}\wedge\cdots\wedge
  \widehat{\dd x_{i_j}}\wedge\cdots\wedge\dd x_{i_k},
\end{aligned}
\]
where the hat denotes omission of the corresponding factor.
For a nonzero linear form $a=\sum_i a_i x_i$, denote
$e_a=\dd a/a$.

\begin{proposition}\label{prop:operators}
    The operators $\dd$ and $\iota$ satisfy the following properties.
    \begin{enumerate}
    [label=\textup{(\roman*)},ref=(\roman*)]
        \item\label{it:operators-square} $\dd^2=\iota^2=0$.
        \item\label{it:operators-product} For $\alpha\in\Omega^k,\beta\in\Omega^\ell$, we have 
        \[
        \dd(\alpha\wedge\beta)=\dd\alpha\wedge\beta+(-1)^k\alpha\wedge\dd\beta,\quad\iota(\alpha\wedge\beta)=\iota\alpha\wedge\beta+(-1)^k\alpha\wedge\iota\beta.
        \]
        \item\label{it:operators-log} For non-zero linear forms $a,b$, we have
        \[
  \dd e_a=-\frac{\dd a\wedge\dd a}{a^2}=0,\qquad
  \iota e_a=\frac{\sum_i a_i x_i}{a}=1,\qquad
  e_a-e_b=\frac{\dd(a/b)}{a/b}.
\]
    \end{enumerate}
\end{proposition}

For an ordered list $I=(a_1,\ldots,a_k)$ of nonzero linear forms, denote
\[
  e_I=e_{a_1}\wedge\cdots\wedge e_{a_k}.
\]
Since $\iota e_{a_j}=1$, the product rule gives
\[
  \iota e_I=\sum_{j=1}^k(-1)^{j-1}e_{I\setminus\{a_j\}},
\]
where $I\setminus\{a_j\}$ denotes the list obtained by deleting
the $a_j$ entry of $I$.

For any nonzero linear form $b$ and any ordered list
$I=(a_1,\ldots,a_k)$ of nonzero linear forms, denote
\[
  v_b(I)=\bigwedge_{j=1}^k(e_{a_j}-e_b).
\]
Both $\dd$ and $\iota$ vanish on each factor and hence on $v_b(I)$.
Since
\begin{equation}\label{eq:full-wedge}
  e_b\wedge v_b(I)=e_b\wedge e_I
  =\frac{\dd b\wedge\dd a_1\wedge\cdots\wedge\dd a_k}
         {b\,a_1\cdots a_k},
\end{equation}
applying $\iota$ gives
\begin{equation}\label{eq:v-iota}
  v_b(I)=\iota(e_b\wedge e_I)=e_I-e_b\wedge\iota e_I.
\end{equation}
Thus $v_b(I)$ vanishes if and only if the numerator in
\eqref{eq:full-wedge} vanishes. Its coefficients are the minors of
order $k+1$ of the matrix whose rows are the coefficient vectors
of $b,a_1,\ldots,a_k$. Hence
\begin{equation}\label{eq:independence}
  v_b(I)\ne0
  \quad\Longleftrightarrow\quad
  b,a_1,\ldots,a_k\text{ are linearly independent}.
\end{equation}
When $k=n-1$, denote the determinant of the above matrix by
$\det(b,I)$.

Denote
\[
  \omega=\iota(e_{x_1}\wedge\cdots\wedge e_{x_n})=(e_{x_2}-e_{x_1})\wedge\cdots\wedge(e_{x_n}-e_{x_1}).
\]
Here the second equation follows from the first equation of \eqref{eq:v-iota}.
Since
\[
  \iota(\dd x_1\wedge\cdots\wedge\dd x_n)=M\omega,
\]
applying $\iota$ to \eqref{eq:full-wedge} gives
\begin{equation}\label{eq:form-determinant}
  v_b(I)=\frac{M\det(b,I)}{b\prod_{a\in I}a}\,\omega.
\end{equation}

For any nonzero linear forms $a,b$ and $k\geq1$, we also have
\begin{equation}\label{eq:change-reference}
\begin{aligned}
  v_a(I)-v_b(I)
    &=-(e_a-e_b)\wedge\iota e_I\\
    &=-(e_a-e_b)\wedge
      \sum_{j=1}^k(-1)^{j-1}v_b(I\setminus\{a_j\}).
\end{aligned}
\end{equation}
Indeed, since $\iota^2=0$, we have
$\iota e_I=\iota(e_b\wedge\iota e_I)$. Expanding the inner
$\iota e_I$ by deletion gives the second equality.

Regard the entries of $\cA=(x_1,\ldots,x_n,L_1,\ldots,L_r)$ as
distinct labels, even when the corresponding forms coincide.
Let $\cB$ be the set of ordered bases drawn from $\cA$.
For $k\geq0$, define
\[
  \cA^k=\spa_{\K}
  \{e_I:I\text{ is an ordered list of }k\text{ distinct labels in }\cA\}.
\]
Clearly, $\dd$ vanishes on $\cA^k$ and $\iota\cA^k\subseteq\cA^{k-1}$
for $k\geq1$. Denote
\[
  V=\{\eta\in\cA^{n-1}:\iota\eta=0\}.
\]

\begin{proposition}\label{prop:V}
The space $V$ has the following properties.
\begin{enumerate}[label=\textup{(\roman*)},ref=(\roman*)]
  \item\label{it:V-closed} $0\ne\omega\in V$ and
  $\dd\eta=\iota\eta=0$ for every $\eta\in V$.

  \item\label{it:V-span} (Exactness) For every $b\in\cA$,
  \[
    V=\iota\cA^n=\iota(e_b\wedge\cA^{n-1})
     =\spa_{\K}\{v_b(I):(b,I)\in\cB\}.
  \]

  \item\label{it:V-polynomial} We have
  \[
    V=\spa_{\K}\left\{\frac{M}{\prod_{a\in B}a}\,\omega:B\in\cB\right\}
     =\frac{\omega}{E}\,\spa_{\K}
       \left\{\prod_{a\in\cA\setminus B}a:B\in\cB\right\}.
  \]
\end{enumerate}
\end{proposition}

\begin{proof}
Since $\iota^2=0$, we have $\omega\in V$.
The rest of \ref{it:V-closed} follows from the definition of $V$.

For \ref{it:V-span}, fix $b\in\cA$. Since $\iota^2=0$,
\[
  \iota(e_b\wedge\cA^{n-1})\subseteq\iota\cA^n\subseteq V.
\]
Conversely, for every $\eta\in V$,
\[
  \iota(e_b\wedge\eta)=\eta-e_b\wedge\iota\eta=\eta.
\]
The last equality follows from $v_b(I)=\iota(e_b\wedge e_I)$ and
\eqref{eq:independence}. In particular, we may choose a $\K$-basis
of $V$ from the forms $v_b(I)$ with $(b,I)\in\cB$.

For \ref{it:V-polynomial}, let $B=(b,I)$ range over $\cB$.
By \ref{it:V-span}, the forms $v_b(I)$ span $V$, and by
\eqref{eq:form-determinant},
\[
  v_b(I)=\det(b,I)\frac{M}{\prod_{a\in B}a}\,\omega.
\]
The first equality follows since $\det(b,I)\ne0$, and the second
since $\prod_{a\in\cA}a=ME$.
\end{proof}

\subsection{Reduction to an exact form}\label{subsec:reduction}

By Proposition~\ref{prop:V}\ref{it:V-polynomial}, we may write any
$\eta\in V$ as $\eta=(H/E)\omega$. Since each $B\in\cB$ omits
exactly $r$ labels of $\cA$, $H$ is homogeneous of degree $r$.
As $g=EP/x^c$, we obtain
\[
  \omega-g\eta=\left(1-\frac{PH}{x^c}\right)\omega.
\]
We shall show that if $\omega-g\eta$ is an exact form, then the
constant term of $PH/x^c$ is $1$.

Let $\CT$ denote the constant term in the field of iterated Laurent
series $\K((x_1))\cdots((x_n))$ (see \cite[Section~2]{Xin}).
In this field every rational function $f$ has an expansion
\[
  f=\sum_{j\geq j_0}f_j(x_1,\ldots,x_{n-1})x_n^j,\qquad
  f_j\in\K((x_1))\cdots((x_{n-1})).
\]

\begin{lemma}\label{lem:constant-term}
Let $f\in\Omega^0$ and $\zeta\in\Omega^{n-2}$ satisfy
$\dd\zeta=f\omega$. Then $\CT(f)=0$.
\end{lemma}

\begin{proof}
For every rational function $u$, we have
\[
  \dd u=\sum_{i=1}^n x_i\frac{\partial u}{\partial x_i}\,e_{x_i},
  \qquad
  \CT\left(x_i\frac{\partial u}{\partial x_i}\right)=0,
\]
since $x_i\partial/\partial x_i$ multiplies each monomial by its
$x_i$-exponent.

Write $\zeta=\sum_I u_I e_I$, where $I$ ranges over all increasing
lists of $n-2$ coordinate forms. Since $\dd e_I=0$, we have
\[
  \dd\zeta=\sum_I\dd u_I\wedge e_I
  =\sum_I\sum_{i=1}^n
  x_i\frac{\partial u_I}{\partial x_i}\,e_{x_i}\wedge e_I.
\]
Thus every coefficient of $\dd\zeta$ in the basis of wedge products
of the $e_{x_i}$ with increasing indices has zero constant term.
In particular, the coefficient of
$e_{x_2}\wedge\cdots\wedge e_{x_n}$ in $\dd\zeta=f\omega$
is $f$, so $\CT(f)=0$.
\end{proof}

We can therefore reduce Theorem~\ref{thm:coefficient} to the following
statement.

\begin{theorem}\label{thm:exact-form}
Let $L_i,p_i,c_j$ satisfy the conditions in Theorem~\ref{thm:coefficient}, with
$\sum_{j=1}^n c_j=\sum_{i=1}^r(p_i+1)$, and denote $g=\frac{\prod_{i=1}^r L_i^{p_i+1}}{\prod_{j=1}^n x_j^{c_j}}$.
For $n\geq2$, there exist $\theta_0\in V$ and
$\zeta\in\Omega^{n-2}$ such that
\[
  \omega-g\theta_0=\dd\zeta.
\]
\end{theorem}

\begin{proof}[Proof of Theorem~\ref{thm:coefficient} assuming Theorem~\ref{thm:exact-form}]
If $n=1$, every $L_i$ is a nonzero multiple of $x_1$, so $P$ is a
nonzero multiple of $x_1^{\sum_i p_i}$ and $\sum_i p_i\leq c_1$.

For $n\geq2$, take $\theta_0$ and $\zeta$ as in
Theorem~\ref{thm:exact-form}. By Proposition~\ref{prop:V}\ref{it:V-polynomial},
we have $\theta_0=(H/E)\omega$ for some homogeneous polynomial $H$ of
degree $r$. Hence
\[
  \dd\zeta=\omega-g\theta_0
  =\left(1-\frac{PH}{x^c}\right)\omega.
\]
By Lemma~\ref{lem:constant-term},
\[
  1=\CT\left(\frac{PH}{x^c}\right)
   =[x^c](PH)
   =\sum_{0\leq\alpha\leq c}[x^\alpha]P\,[x^{c-\alpha}]H.
\]
Thus $[x^\alpha]P\ne0$ for some $0\leq\alpha\leq c$.
\end{proof}

\section{Differential forms with parameters}\label{sec:parameters}

In this section we introduce the tools needed to prove
Theorem~\ref{thm:exact-form}.
Give each label $a\in\cA$ an independent parameter $\lambda_a$.
For $S\subseteq\cA$, write $\lambda_S=\sum_{a\in S}\lambda_a$,
and similarly for other parameter vectors.

We also regard each $\Omega^k$ as a vector space over $\K$.
For any $\K$-vector space $W$ of forms, write
\[
  W[\lambda]=W\otimes_{\K}\K[\lambda],
  \qquad W(\lambda)=W\otimes_{\K}\K(\lambda).
\]
Thus $W[\lambda]$ consists of polynomials in $\lambda$ with coefficients
in $W$, and $W(\lambda)$ consists of quotients $\xi/C$ with
$\xi\in W[\lambda]$ and $0\ne C\in\K[\lambda]$. In particular, the
common denominator $C$ is independent of $x$. We extend $\dd$ and
$\iota$ by $\K(\lambda)$-linearity.

Choose a linear form $q$ outside every proper subspace spanned by a
sublist of $\cA$. This is possible since a finite union of proper
subspaces cannot cover a vector space over the infinite field $\K$
(see \cite[Section~1]{Khare}). Set
\[
  w_\lambda=\sum_{a\in\cA}\lambda_a(e_a-e_q),
  \qquad
  D_\lambda\xi=\dd\xi+w_\lambda\wedge\xi
  \quad\bigl(\xi\in\Omega^k(\lambda)\bigr).
\]
Then $D_\lambda$ maps $\Omega^k(\lambda)$ to $\Omega^{k+1}(\lambda)$
and $\Omega^k[\lambda]$ to $\Omega^{k+1}[\lambda]$. The operator $D_\lambda$ is a twisted de Rham differential,
which arises naturally in the study of hyperplane arrangements
(see, e.g., \cite{ESV}). Let $\bm{1}_a$ be the unit vector at label $a$. 

\begin{proposition}\label{prop:twisted}
    The operator $D_\lambda$ has the following properties.
    \begin{enumerate}
    [label=\textup{(\roman*)},ref=(\roman*)]
        \item\label{it:twisted-square} For $\xi\in\Omega^k(\lambda)$, $D_\lambda^2\xi=\dd w_\lambda\wedge\xi+w_\lambda\wedge w_\lambda\wedge\xi=0.$
        \item\label{it:twisted-shift} For $h,b\in\cA$ and $\xi\in\Omega^k(\lambda)$, the product rule gives
        \[
        D_\lambda\left(\frac hb\,\xi\right)=\frac hb\,D_{\lambda+\bm{1}_h-\bm{1}_b}\xi.
        \]
    \end{enumerate}
\end{proposition}

The same identity of Proposition~\ref{prop:twisted}\ref{it:twisted-shift} holds with $\lambda$ replaced by any translate
$\mu=\lambda+m$, $m\in\mathbb Z^{\cA}$. Such a translation preserves
both $\K[\lambda]$ and $\K(\lambda)$.

By Proposition~\ref{prop:V}\ref{it:V-closed} and
$\K(\lambda)$-linearity, we have
\[
  \dd\eta=\iota\eta=0\qquad\text{for every }\eta\in V(\lambda).
\]
The same holds for $w_\lambda$, since both $\dd$ and $\iota$ vanish
on each $e_a-e_q$.

We establish the following lemmas regarding $w_\lambda$ and $D_\lambda$.

\begin{lemma}\label{lem:decomposition}
For any $b,h\in\cA$ and $\eta\in V(\lambda)$, there are
$\eta'\in V(\lambda)$ and $\xi\in\Omega^{n-2}(\lambda)$ with
\[
  \frac bq\,\eta=\frac hq\,\eta'+w_\lambda\wedge\xi,
  \qquad \dd\xi=\iota\xi=0.
\]
\end{lemma}

\begin{proof} Suppose $0\ne Q\in\K[\lambda]$ and $Q\eta\in V[\lambda]$.
By Proposition~\ref{prop:V}\ref{it:V-span}, $Q\eta$ is a
$\K[\lambda]$-linear combination of the forms $v_b(I)$ with
$(b,I)\in\cB$. It suffices to treat each such form, since we can
then take the same linear combination and divide by $Q$.

By the choice of $q$, the list $(q,I)$ is a basis. By
\eqref{eq:form-determinant},
\begin{equation}\label{eq:reference-q}
  \frac bq\,v_b(I)=\frac{\det(b,I)}{\det(q,I)}\,v_q(I).
\end{equation}
If $h\notin\spa I$, then $(h,I)\in\cB$. Applying
\eqref{eq:reference-q} with $h$ in place of $b$, we may take
\[
  \eta'=\frac{\det(b,I)}{\det(h,I)}v_h(I),\qquad \xi=0.
\]

A set $F\subseteq\cA$ is called a \emph{flat} if $F=\cA\cap\spa F$.
Suppose $h\in\spa I$ and denote $F=\cA\cap\spa I$. Then $h\in F$ and
$b\notin F$. For $G\subseteq F$, write
\[
  w_\lambda(G)=\sum_{a\in G}\lambda_a(e_a-e_q).
\]
We claim that for every flat $G\subseteq F$ containing $h$ and every
ordered basis $L$ of $\spa G$ drawn from $G$, we have
\begin{equation}\label{eq:flat-expansion}
  v_q(L)=\sum_J c_J\,w_\lambda(G)\wedge v_q(J),
\end{equation}
where $(h,J)$ is a basis of $\spa G$ drawn from $G$.

Write $L=(a_1,\ldots,a_k)$. For $a\in G$ we have $v_a(L)=0$ by
\eqref{eq:independence}. Apply \eqref{eq:change-reference} with
reference form $q$, multiply by $\lambda_a$ and sum over $a\in G$.
This gives
\begin{equation}\label{eq:expand-first}
\begin{split}
  \lambda_G v_q(L)&=\sum_{a\in G}\lambda_a(v_q(L)-v_a(L))\\
  &=\sum_{j=1}^k(-1)^{j-1}
           w_\lambda(G)\wedge v_q(L\setminus\{a_j\}).
\end{split}
\end{equation}
We prove \eqref{eq:flat-expansion} by induction on $k$. Write $L'=L\setminus\{a_j\}$.
If $h\notin\spa L'$, then $(h,L')$ is a basis of $\spa G$, so \eqref{eq:expand-first} meets the requirements of \eqref{eq:flat-expansion}. This covers $k=1$.

Otherwise $S=\cA\cap\spa L'$ is a flat of rank $k-1$ containing $h$.
By induction, $v_q(L')=w_\lambda(S)\wedge U$, where $U$ is a linear combination
of $v_q(J')$ with $(h,J')$ a basis of $\spa S$ drawn from $S$.
Since $w_\lambda(G)\wedge w_\lambda(G)=0$,
\[
  w_\lambda(G)\wedge v_q(L')
  =w_\lambda(G)\wedge(w_\lambda(S)-w_\lambda(G))\wedge U
  =-\sum_{a\in G\setminus S}\lambda_a
                  w_\lambda(G)\wedge(e_a-e_q)\wedge U.
\]
For each $a\in G\setminus S$, the list $(h,a,J')$ is a basis of
$\spa G$. Substituting in \eqref{eq:expand-first} and dividing by
$\lambda_G$ proves \eqref{eq:flat-expansion}.

Apply \eqref{eq:flat-expansion} with $G=F$ and $L=I$. Denote
$\xi_0=\sum_J c_Jv_q(J)$. Both $\dd$ and $\iota$ vanish on each
$v_q(J)$, so $\dd\xi_0=\iota\xi_0=0$. We have
\[
\begin{split}
    v_q(I)&=w_\lambda(F)\wedge\xi_0=w_\lambda\wedge\xi_0
      -\left(\sum_{a\notin F}\lambda_a (e_a-e_q)\right)\wedge\left(\sum_J c_J v_q(J)\right)\\
    &=w_\lambda\wedge\xi_0
      -\sum_J c_J\sum_{a\notin F}\lambda_a v_q(a,J).
\end{split}
\]
For $a\notin F$, we have $(h,a,J)\in\cB$, so
\eqref{eq:form-determinant} gives
\[
  v_q(a,J)=\frac hq\,\frac{\det(q,a,J)}{\det(h,a,J)}\,v_h(a,J).
\]
Since $v_h(a,J)\in V$, the double sum belongs to $(h/q)V(\lambda)$.
Returning to \eqref{eq:reference-q} gives the required identity with
$\xi=\det(b,I)\xi_0/\det(q,I)$. 
\end{proof}

{\it Remark.}
In the above proof, each denominator factor comes from \eqref{eq:expand-first} and the induction step, hence has the form $\lambda_S$ for flats $S$ with $h\in S\subseteq G\subseteq F$ and $b\notin F$. Thus, having $Q\eta\in V[\lambda]$, the only possible denominator factors of $Q\eta'$ are such $\lambda_S$. We shall use this fact in Section \ref{sec:exchange}.

Next we shall prove a decomposition result for form $\psi\in\Omega^{n-1}(\lambda)$ satisfying
$\dd\psi=\iota\psi=0$. We first give a characterization of such forms.

\begin{lemma}\label{lem:homogeneous-forms}
A form $\psi\in\Omega^{n-1}(\lambda)$ satisfies
$\dd\psi=\iota\psi=0$ if and only if it is a
$\K(\lambda)$-linear combination of forms $f\omega$,
where $f$ is a homogeneous rational function of degree zero
in $x_1,\ldots,x_n$ over $\K$.
\end{lemma}

\begin{proof}
Clearing parameter denominators and comparing coefficients,
it suffices to consider $\psi\in\Omega^{n-1}$. Denote $y_i=x_i/x_1$ for $2\leq i\leq n$. Then
\[
  e_{x_1},\quad
  \frac{\dd y_i}{y_i}=e_{x_i}-e_{x_1}
  \quad(2\leq i\leq n)
\]
form a basis of $\Omega^1$, and
\[
  \omega=\frac{\dd y_2}{y_2}\wedge\cdots
  \wedge\frac{\dd y_n}{y_n}.
\]
Since $\iota(e_{x_1})=1$ and $\iota(\dd y_i/y_i)=0$, $\iota\psi=0$ if and only if
$\psi=f\omega$ for some rational function $f$.

In the coordinates $x_1,y_2,\ldots,y_n$, since $\dd y_i\wedge\dd y_i=0$, we have $\dd y_i\wedge\omega=0$, thus
\[
  \dd(f\omega)=\frac{\partial f}{\partial x_1}
  \,\dd x_1\wedge\omega+\sum_{i=2}^n\frac{\partial f}{\partial y_i}
  \,\dd y_i\wedge\omega=\frac{\partial f}{\partial x_1}
  \,\dd x_1\wedge\omega.
\]
Since $\K$ has characteristic zero, this vanishes if and only if
$f\in\K(y_2,\ldots,y_n)$, or equivalently, $f$ is homogeneous
of degree zero.
\end{proof}

The following logarithmic decomposition theorem is closely related to Varchenko's
work on the Aomoto complex and the critical points of master
functions~\cite[Section~2.18]{Varchenko}.
We give an elementary proof.

\begin{theorem}\label{thm:log-decomposition}
Let $\psi\in\Omega^{n-1}(\lambda)$ satisfy $\dd\psi=\iota\psi=0$.
Then there exists a unique $\eta\in V(\lambda)$ such that
\[
  \psi=\eta+w_\lambda\wedge\xi
\]
for some $\xi\in\Omega^{n-2}(\lambda)$.
\end{theorem}

\begin{proof}
\emph{Existence.}
Let $\overline V$ be the image of $V(\lambda)$ in
\[
  \Omega^{n-1}(\lambda)/
  \bigl(w_\lambda\wedge\Omega^{n-2}(\lambda)\bigr).
\]
By Proposition~\ref{prop:V}\ref{it:V-span}, $\overline V$
is finite-dimensional over $\K(\lambda)$. It suffices to show that $\overline\psi\in\overline V$.

We show that
\[
  \frac{x_i}{x_1}\overline V\subseteq\overline V
  \qquad(2\leq i\leq n).
\]
Indeed, for each $\overline\eta\in\overline V$ with preimage
$\eta\in V(\lambda)$, taking $b=x_i$ and $h=x_1$ in
Lemma~\ref{lem:decomposition} gives $\eta'\in V(\lambda)$ with
$x_i\overline\eta/q=x_1\overline{\eta'}/q$.
Thus $x_i\overline\eta/x_1=\overline{\eta'}\in\overline V$.

The rational functions $f\in\K(x_1,\ldots,x_n)$ satisfying
$f\overline V\subseteq\overline V$ form a field, since
multiplication by any nonzero such $f$ is injective on
$\overline V$ and hence surjective. This field therefore contains
\[
  \K(x_2/x_1,\ldots,x_n/x_1).
\]
Since $\omega\in V$, existence follows immediately from
Lemma~\ref{lem:homogeneous-forms}.

\emph{Uniqueness.}
Given $\lambda$ and an independent set $I$ of $n-1$ labels, we first introduce a parameter substitution $\pi_I$, which satisfies
\begin{itemize}
    \item $\pi_I(\lambda_a)=\lambda_a$ for $a\notin I$;
    \item $\pi_I(w_\lambda)=0$, i.e. $\sum_a\pi_I(\lambda_a)(e_a-e_q)=0$.
\end{itemize}
By the choice of $q$,
the list $(q,I)$ is a basis. For each $a\notin I$, write
\begin{equation}\label{eq:expression}
  a=c_{a0}q+\sum_{b\in I}c_{ab}b.
\end{equation}
Dividing by $q$ and differentiating gives
\[
  \frac aq(e_a-e_q)=\dd\left(\frac aq\right)
  =\sum_{b\in I}c_{ab}\dd\left(\frac bq\right)
  =\sum_{b\in I}c_{ab}\frac bq(e_b-e_q).
\]
Substituting into the expression for $w_\lambda$, we obtain
\begin{equation}\label{eq:z}
  w_\lambda=\sum_{b\in I}z_b(e_b-e_q),
  \qquad z_b=\lambda_b+b\sum_{a\notin I}c_{ab}\frac{\lambda_a}{a}.
\end{equation}
Thus we may take the substitution
\begin{equation}\label{eq:pi}
  \pi_I(\lambda_b)=
  \begin{cases}
    \displaystyle -b\sum_{a\notin I}c_{ab}\frac{\lambda_a}{a},
      & b\in I,\\[5pt]
    \lambda_b, & b\notin I
  \end{cases}
\end{equation}
to satisfy both properties.
For $\rho=\sum_\alpha\rho_\alpha\lambda^\alpha\in\Omega^k[\lambda]$,
denote
\[
  \pi_I\rho=\sum_\alpha\rho_\alpha
  \prod_{a\in\cA}\pi_I(\lambda_a)^{\alpha_a}.
\]

We will prove that
\begin{equation}\label{eq:detect}
  \eta\in V[\lambda],\quad\pi_I\eta=0\quad\text{for all $I$}
      \quad\Longrightarrow\quad\eta=0.
\end{equation}
Indeed, given two representations of $\psi$, subtract them and clear
all parameter denominators. The resulting element of $V[\lambda]$ is
a multiple of $w_\lambda$ under exterior multiplication, which vanishes
under $\pi_I$ since $\pi_I(w_\lambda)=0$. Thus \eqref{eq:detect} implies uniqueness.

Applying Proposition~\ref{prop:V}\ref{it:V-polynomial} to each
coefficient of $\eta\in V[\lambda]$, we may write
\[
  \eta=\frac{H}{E}\,\omega,\qquad
  H\in\spa_{\K[\lambda]}
  \left\{\prod_{a\in\cA\setminus B}a:B\in\cB\right\}.
\]
Thus $H$ is homogeneous of degree $|\cA|-n$ in $x$.
For any subspace $U\leq\K^n$ and $B\subseteq\cA$, denote
$N_U(B)=|\{a\in B:a|_U\ne0\}|$.
Fix a basis $v_1,\ldots,v_d\in\K^n$ of $U$ and write
\[
  x=(x_1,\ldots,x_n),\qquad u=\sum_{j=1}^d s_jv_j,
\]
where $x_1,\ldots,x_n,s_1,\ldots,s_d$ are independent variables. Introducing a further variable $t$,
we have
\begin{equation}\label{eq:partial-degree}
  \deg_t H(x+tu)\leq N_U(\cA)-\dim U.
\end{equation}
Indeed, it suffices to consider $\prod_{a\in\cA\setminus B}a$ with some
$B\in\cB$. Since $B$ is a basis, the restrictions of its forms
to $U$ span the space of all linear forms on $U$. Hence
$N_U(B)\geq\dim U$. As $a(x+tu)=a(x)+ta(u)$, we have
\[
  \deg_t\prod_{a\in\cA\setminus B}a(x+tu)
  =N_U(\cA)-N_U(B)
  \leq N_U(\cA)-\dim U.
\]

We prove by induction on $|\cA|$ that, for any spanning list $\cA$
of nonzero linear forms and any $H$ homogeneous of degree $|\cA|-n$ in $x$, if $H$ satisfies \eqref{eq:partial-degree} for every subspace $U$ and $\pi_I H=0$ for every $I$, then $H=0$.
For $n=1$, $\pi_I$ is the identity.
Suppose $n\geq2$ and $H\ne0$. Fix $h\in\cA$.

We first observe that $\pi_I(\lambda_h)\ne0$ for every $I$.
This is clear if $h\notin I$. Otherwise, choose
$a\in\cA\setminus\spa I$. In \eqref{eq:expression}, we have
$c_{a0}\ne0$ since $a\notin\spa I$. If $c_{ah}=0$, then
$q\in\spa((I\setminus\{h\})\cup\{a\})$, contrary to the choice
of $q$. Thus the coefficient of $\lambda_a$ in
$\pi_I(\lambda_h)$ is nonzero.
Consequently, cancelling the highest power of $\lambda_h$ dividing
$H$ preserves the conditions for $H$, and we may assume that
$H_0=H|_{\lambda_h=0}\ne0$.

We claim that $H_0$ vanishes on $Y=\ker h$. We have $\dim Y=n-1$.
If another label $a\in\cA$ is proportional to $h$, then both $a$ and $h$ vanish on $Y$, thus $N_Y(\cA)\leq|\cA|-2$. For $u\in Y$, $H_0(u)\neq0$ would give
\[
  H_0(tu)=t^{|\cA|-n}H_0(u),\qquad
  \deg_t H_0(tu)\leq N_Y(\cA)-\dim Y<|\cA|-n,
\]
a contradiction.

Otherwise the restricted list $(a|_Y:a\ne h)$ consists of nonzero
forms and spans the space of all linear forms on $Y$.
The required homogeneous degree is unchanged, as both the dimension
and the number of labels drop by one.
For every $U\leq Y$, $N_U(\cA)$ is unchanged, so
\eqref{eq:partial-degree} still holds.

We check that $q|_Y$ satisfies the same condition as $q$ for the
restricted list, i.e.
$q|_Y$ is not a linear combination of at most $n-2$ restricted
forms. Indeed, if
\[
  q|_Y=\sum_{a\in S}c_a a|_Y,\qquad |S|\leq n-2,
\]
then $q-\sum_{a\in S}c_a a$ vanishes on $Y=\ker h$ and hence
is a multiple of $h$. Thus $q$ is a linear combination of at most
$n-1$ labels, contrary to the choice of $q$.

Now let $J$ be any set of $n-2$ labels whose restrictions to $Y$
are linearly independent. Then $I=J\cup\{h\}$ is linearly
independent. By \eqref{eq:expression}, for every $a\notin I$,
we have
\[
  a|_Y=c_{a0}q|_Y+\sum_{b\in J}c_{ab}b|_Y.
\]
Since $a|_Y\ne0$ for every $a\notin I$, we may restrict
\eqref{eq:pi} to $Y$, and let $\pi'_J$ be the substitution 
for the restricted list with reference form $q|_Y$. Using the above expansion and $h|_Y=0$,
we obtain
\[
  (\pi_I(\lambda_b))|_Y=
  \begin{cases}
    0, & b=h,\\
    \pi'_J(\lambda_b), & b\ne h.
  \end{cases}
\]
Hence
\[
  \pi'_J(H_0|_Y)=(\pi_I H)|_Y=0.
\]
Since this holds for every such $J$, induction gives
$H_0|_Y=0$, proving the claim.

Thus $H_0=hG$. Write $\cA'=\cA\setminus\{h\}$.
Then $G$ is homogeneous of degree $|\cA'|-n$ in $x$.
For every $U\leq\K^n$, we have
\[
  \deg_t h(x+tu)
  =N_U(\cA)-N_U(\cA'),
\]
since $h(u)$ is identically zero if and only if $h|_U=0$.
By additivity of degree in $t$, it follows that
\[
  \deg_t G(x+tu)\leq N_U(\cA')-\dim U.
\]
The list $\cA'$ must span, as otherwise taking
$U=\bigcap_{a\in\cA'}\ker a$ gives a negative degree bound.
Finally, choose $I$ avoiding $h$ and set $\lambda_h=0$ in
$\pi_I H=0$. By \eqref{eq:pi}, this gives precisely the
substitution for $\cA'$, so cancelling $h$ gives
$\pi_I G=0$ for $\cA'$.
Induction yields $G=0$, a contradiction.
This proves \eqref{eq:detect}.
\end{proof}

The preceding results concern exterior multiplication by $w_\lambda$.
We now pass to the twisted de Rham differential $D_\lambda$.
We call $\xi$ a \emph{primitive} of $\eta$ if $D_\lambda\xi=\eta$.
Even when $\eta$ is polynomial in $\lambda$, a given primitive may
have a pole at $\lambda=0$. The next theorem allows us to choose
a polynomial primitive of lower degree. The division step
\eqref{eq:division} in its proof is a standard consequence of
the exactness of the Koszul complex on a sequence of indeterminates
(see \cite[Tag~062F]{Stacks}). We give a direct proof.
Write $\deg_\lambda$ for total degree in $\lambda$.

\begin{theorem}\label{thm:polynomial-primitives}
Let $1\leq k<n$ and $0\ne\eta\in\Omega^k[\lambda]$.
If $\eta=D_\lambda\xi$ for some $\xi\in\Omega^{k-1}(\lambda)$, then
$\eta=D_\lambda\beta$ for some $\beta\in\Omega^{k-1}[\lambda]$ with
$\deg_\lambda\beta<\deg_\lambda\eta$.
\end{theorem}

\begin{proof}
Fix $I$ of $n-1$ independent labels and let $\pi_I$ be as in \eqref{eq:pi}. We claim that if
$\rho\in\Omega^s[\lambda]$ and $w_\lambda\wedge\rho=0$, then
\begin{equation}\label{eq:division}
  \rho-\pi_I\rho\in w_\lambda\wedge\Omega^{s-1}[\lambda].
\end{equation}

In particular, if $s<n-1$, then $\pi_I\rho=0$.
Indeed, for $(z_b)_{b\in I}$ in \eqref{eq:z}, \eqref{eq:division} implies
\[
  0=w_\lambda\wedge\pi_I\rho
  =\sum_{b\in I}z_b(e_b-e_q)\wedge\pi_I\rho.
\]
Since $\pi_I\rho$ is independent of the $z_b$, we have
$(e_b-e_q)\wedge\pi_I\rho=0$ for every $b\in I$.
Since the forms $e_b-e_q$ are linearly independent, every nonzero
term in the basis expansion of $\pi_I\rho$ must contain all
$n-1$ factors $e_b-e_q$. This is impossible when $s<n-1$.

Denote $u_b=e_b-e_q$ for $b\in I$. We use the basis $e_q,(u_b)_{b\in I}$
of $\Omega^1$ and the coordinates $(z_b)_{b\in I},(\lambda_a)_{a\notin I}$. For $b\in I$, write
\[
  w_\lambda=w'+z_bu_b,\qquad
  \rho=\alpha+u_b\wedge(\gamma+z_b\sigma_b),
\]
where none of $w',\alpha,\gamma,\sigma_b$ involves $u_b$ and
$\gamma$ is independent of $z_b$. Comparing the terms containing
$u_b$ in $w_\lambda\wedge\rho=0$ gives
\[
  z_b(\alpha-w'\wedge\sigma_b)=w'\wedge\gamma.
\]
The right-hand side is independent of $z_b$, so both sides vanish.
Hence
\[
  \rho-w_\lambda\wedge\sigma_b
  =\rho-w'\wedge\sigma_b-z_bu_b\wedge\sigma_b
  =\rho-\alpha-z_bu_b\wedge\sigma_b
  =u_b\wedge\gamma.
\]
Since $w_\lambda\wedge w_\lambda=0$ and $\pi_Iw_\lambda=0$, we have
\[
  w_\lambda\wedge(u_b\wedge\gamma)=0,\qquad
  \pi_I(u_b\wedge\gamma)=\pi_I\rho.
\]
We may therefore replace $\rho$ by $u_b\wedge\gamma$
and repeat the argument for the remaining labels in $I$.
Note that if $\rho$ is independent of some $z_c$ with $c\ne b$,
then so is $\gamma$ by the uniqueness of the above decomposition.
Thus, after one such step for each $b\in I$, the remainder
\[
  R=\rho-w_\lambda\wedge\sum_{b\in I}\sigma_b
\]
is independent of all $z_b$, whence $R=\pi_I R=\pi_I\rho$.
This proves \eqref{eq:division}.

Choose $0\ne C\in\K[\lambda]$ such that $C\xi\in\Omega^{k-1}[\lambda]$.
Since $D_\lambda(C\xi)=C\eta$, we may choose
$\zeta\in\Omega^{k-1}[\lambda]$ of least degree satisfying
$D_\lambda\zeta=C\eta$.
Let $C_j,\eta_m,\zeta_\ell$ be the leading homogeneous parts of
$C,\eta,\zeta$, respectively, where labels denote degrees. 

If $w_\lambda\wedge\zeta_\ell=0$,
then \eqref{eq:division}, together with the fact that $k-1<n-1$, gives
$\zeta_\ell=w_\lambda\wedge\tau$ for some $\tau$ homogeneous of
degree $\ell-1$. Since $D_\lambda^2=0$, replacing $\zeta$ by
$\zeta-D_\lambda\tau$ contradicts minimality.
Thus $w_\lambda\wedge\zeta_\ell\ne0$.

By \eqref{eq:detect} applied to $C_j\omega$, choose $I$ with
$\pi_I C_j\ne0$. Note that $D_\lambda=\dd+w_\lambda\wedge\cdot$, where $\dd$ does not increase the degree in $\lambda$ and $w_\lambda\wedge\cdot$ increases the degree by 1; comparing leading terms and applying $\pi_I$, we obtain
\[
  w_\lambda\wedge C_j\eta_m=w_\lambda\wedge w_\lambda\wedge\zeta_\ell=0,\qquad
  (\pi_I C_j)\pi_I\eta_m=\pi_I(w_\lambda\wedge\zeta_\ell)=0.
\]
Thus $w_\lambda\wedge\eta_m=0$ and $\pi_I\eta_m=0$.
By \eqref{eq:division},
$\eta_m=w_\lambda\wedge\beta_{m-1}$ for some
$\beta_{m-1}\in\Omega^{k-1}[\lambda]$ homogeneous of degree $m-1$.
Since
\[
  \eta-D_\lambda\beta_{m-1}=D_\lambda(\xi-\beta_{m-1})
\]
is either zero or of degree less than $m$, the result follows
by induction on $m$.
\end{proof}

\section{Exchanging rows and coordinates}\label{sec:exchange}

We now prove Theorem~\ref{thm:exact-form}. We exchange each
coordinate copy with the row form paired with it in
Section~\ref{sec:forms}. We first show that the product of the
ratios used determines the resulting form. This will allow us to
order the same pairs differently for each flat.

Order the pairs as $(h_1,b_1),\ldots,(h_N,b_N)$, where $h_t$
is the row form and $b_t$ the coordinate. All copies of a label
share its parameter. Set $g_0=1$, $\lambda^{(0)}=\lambda$ and
\[
  g_t=g_{t-1}\frac{h_t}{b_t},
  \qquad
  \lambda^{(t)}=\lambda^{(t-1)}+\bm{1}_{h_t}-\bm{1}_{b_t}
  \qquad(1\leq t\leq N).
\]

\begin{proposition}\label{prop:exchange}
Let $h,b\in\cA$ and $\mu=\lambda+m$ for some $m\in\mathbb Z^{\cA}$.
For every $\eta\in V(\lambda)$ there exist $\eta'\in V(\lambda)$ and
$\xi\in\Omega^{n-2}(\lambda)$ such that
\[
  \eta-\frac hb\,\eta'=D_\mu\xi.
\]
Moreover, if $0\ne Q\in\K[\lambda]$ and $Q\eta\in V[\lambda]$, then
the only possible denominator factors of $Q\eta'$ are $\mu_F$ for
flats $F$ with $h\in F$ and $b\notin F$.
\end{proposition}

\begin{proof}
Denote $\nu=\mu-\bm{1}_b$. Applying Lemma~\ref{lem:decomposition}
with parameters $\nu$ to $\eta$ gives
\[
  \frac bq\,\eta-\frac hq\,\eta'=w_\nu\wedge\rho,
  \qquad \dd\rho=0.
\]
Since $w_\nu=w_\mu+e_q-e_b$, the product rule gives
\[
  D_\mu\left(\frac qb\,\rho\right)
  =\frac qb\,w_\nu\wedge\rho
  =\eta-\frac hb\,\eta'.
\]
Thus we may take $\xi=(q/b)\rho$. By the remark after Lemma \ref{lem:decomposition}, each possible denominator factor
of $Q\eta'$ is $\nu_F$ for a flat $F$ with $h\in F$ and $b\notin F$.
For every such $F$ we have $\nu_F=\mu_F$.
\end{proof}

By Proposition~\ref{prop:V}\ref{it:V-closed}, we may start with
$\eta_0=\omega\in V$. Applying Proposition~\ref{prop:exchange}
successively, we obtain $\eta_t\in V(\lambda)$ and
$\xi_t\in\Omega^{n-2}(\lambda)$ such that
\begin{equation}\label{eq:one-step}
  \eta_{t-1}-\frac{h_t}{b_t}\eta_t
  =D_{\lambda^{(t-1)}}\xi_t
  \qquad (1\leq t\leq N).
\end{equation}
Multiplying \eqref{eq:one-step} by $g_{t-1}$ and using
Proposition~\ref{prop:twisted}\ref{it:twisted-shift} repeatedly gives
\[
  g_{t-1}\eta_{t-1}-g_t\eta_t=D_\lambda(g_{t-1}\xi_t).
\]
Summing the first $t$ identities, we obtain
\begin{equation}\label{eq:endpoint}
  \omega-g_t\eta_t=D_\lambda\Xi_t,
  \qquad \Xi_t=\sum_{s=1}^t g_{s-1}\xi_s.
\end{equation}
We claim that $g_t$ determines $\eta_t$ uniquely.
Indeed, if two orderings give the same $g_t$ but different
$\eta_t$, then subtracting the corresponding identities and
clearing parameter denominators gives
\[
  g_t\rho=D_\lambda\zeta
\]
for some $0\ne\rho\in V[\lambda]$ and
$\zeta\in\Omega^{n-2}(\lambda)$.
Let $m=\deg_\lambda\rho$. By Theorem~\ref{thm:polynomial-primitives}, we may take
$\zeta$ polynomial in $\lambda$ of degree less than $m$.
Hence $m\geq1$. Note that $D_\lambda=\dd+w_\lambda\wedge\cdot$, where $\dd$ does not increase the degree and $w_\lambda\wedge\cdot$ increases the degree by 1; comparing the homogeneous parts of degree 
$m$ gives
\[
  \rho_m=w_\lambda\wedge(\zeta_{m-1}/g_t).
\]
Since $0\ne\rho_m\in V[\lambda]$, this contradicts uniqueness
in Theorem~\ref{thm:log-decomposition} applied to the zero form.
In particular, since $g_N=g$, the form $\theta=\eta_N$ is
independent of the order of the pairs.

\begin{lemma}\label{lem:regular}
There exists $\Delta\in\K[\lambda]$ such that
\begin{equation}\label{eq:regular}
  \Delta(0)\ne0,\qquad \Delta\theta\in V[\lambda].
\end{equation}
\end{lemma}

\begin{proof}
At each step, take $Q$ in Proposition~\ref{prop:exchange} to be the
least common denominator of the coordinates of $\eta_{t-1}$ in a
fixed $\K$-basis of $V$. Since $\eta_0=\omega$, every irreducible
denominator factor of $\theta$ is, up to a scalar, of the form
$\lambda_F+k$ for a nonempty proper flat $F$ and an integer $k$.
Only the factors with $k=0$ vanish at $\lambda=0$.

Fix $F$. For each $t$, write
\[
  \lambda^{(t-1)}_F=\lambda_F+k_t,\qquad
  k_t=\#\{s<t:h_s\in F\}-\#\{s<t:b_s\in F\}.
\]
By Proposition~\ref{prop:exchange}, step $t$ can introduce a factor
for $F$ only if $h_t\in F$ and $b_t\notin F$, and the factor it can
introduce is $\lambda_F+k_t$.

Keep the pairing fixed such that $a_{ij}\neq0$ for each pair $(L_i,x_j)$, as in the beginning of Section \ref{sec:forms}. For the initial steps we first deal with the pairs such that $L_i\in F$ and $x_j\notin F$. If there are none, there is nothing to prove for $F$. Otherwise, let $(L_i,x_j)$ be the first pair. Let $B$ be obtained from the coordinate basis by
replacing $x_j$ with $L_i$. Since $a_{ij}\ne0$, we have $B\in\cB$.
By Proposition~\ref{prop:V}\ref{it:V-polynomial}, we may take
\[
  \eta_1=\frac{M}{\prod_{a\in B}a}\,\omega
        =\frac{x_j}{L_i}\,\omega\in V,\qquad \xi_1=0.
\]
The first step introduces no denominator. At every subsequent step
in this initial group, $k_t=t-1\geq1$. After this group no step can
introduce a factor for $F$. Thus this ordering avoids $\lambda_F$.

Since the parameters are independent, $\lambda_G+k$ is a scalar
multiple of $\lambda_F$ only when $G=F$ and $k=0$.
The reduced denominators of $\theta$ divide the denominators
obtained from every ordering. Applying the preceding argument to
each $F$ shows that their product is nonzero at $\lambda=0$.
We may take this product as $\Delta$.
\end{proof}

\begin{proof}[Proof of Theorem~\ref{thm:exact-form}]
By Lemma~\ref{lem:regular}, choose $\Delta$ satisfying
\eqref{eq:regular}. By \eqref{eq:endpoint} with $t=N$,
\[
  \Delta\omega-g\Delta\theta=D_\lambda(\Delta\Xi_N).
\]
The left-hand side is polynomial in $\lambda$. By
Theorem~\ref{thm:polynomial-primitives}, we may therefore write
\[
  \Delta\omega-g\Delta\theta=D_\lambda\beta
  \qquad\text{with }\beta\in\Omega^{n-2}[\lambda],
\]
taking $\beta=0$ if the left-hand side vanishes.
Since $w_0=0$, setting $\lambda=0$ and dividing by $\Delta(0)$ gives
\[
  \omega-g\theta(0)=\dd\left(\frac{\beta(0)}{\Delta(0)}\right).
\]
Thus $\theta_0=\theta(0)\in V$ and
$\zeta=\beta(0)/\Delta(0)\in\Omega^{n-2}$ have the required properties.
\end{proof}

\section{The strengthening and applications}\label{sec:strengthening}

We show that
Theorem~\ref{thm:coefficient} directly implies Theorem~\ref{thm:one-less}.

\begin{proof}[Proof of Theorem \ref{thm:one-less}]
Take a second set of variables $x'_1,\ldots,x'_n$ and two more
variables $u,v$. Consider
\[
  \prod_{i=1}^r\bigl(L_i(x)+u+v\bigr)^{p_i}
  \prod_{i=1}^r\bigl(L_i(x')+u-v\bigr)^{p_i}.
\]
Give $x_j$ and $x'_j$ the bound $c_j$ and give $u$ and $v$ the
bound $1$. For any nonempty set of the $2r$ forms, let $S$ and $T$
be the sets of indices chosen from the first and second products,
respectively. Both $u$ and $v$ occur in every form. We have
\[
  2+\sum_{j\in N(S)}c_j+\sum_{j\in N(T)}c_j
  \geq\sum_{i\in S}(p_i+1)+\sum_{i\in T}(p_i+1).
\]
By Theorem~\ref{thm:coefficient}, the product has a monomial with
nonzero coefficient satisfying all the bounds.

On the other hand, for $P=\prod_{i=1}^rL_i^{p_i}$, we may write the product as
\[
  \bigl(P(x)+(u+v)Q\bigr)\bigl(P(x')+(u-v)R\bigr)
\]
for some polynomials $Q,R$. If $[x^\alpha]P=0$ for every
$0\leq\alpha\leq c$, then no term involving $P(x)$ or $P(x')$
in this expansion can contribute to such a monomial. The remaining
term is $(u^2-v^2)QR$, in which every monomial has exponent at least
two in $u$ or in $v$, a contradiction.
\end{proof}

\subsection{Proof of the List 1-2-3 Conjecture}\label{subsec:list-123}

For each $e=uv\in E=E(G)$, let the constraint be
\[
  L_e=\sum_{f\ni u}x_f-\sum_{f\ni v}x_f\neq b_v-b_u.
\]
Then, $N(S)$ is exactly the set of edges adjacent to edges in $S$.
Choose a smallest $S\subseteq E$ maximizing $|S|-|N(S)|$. Since $N(S\setminus N(S))\subseteq N(S)\setminus S$,
minimality gives $S\cap N(S)=\varnothing$, so $S$ is a matching.

We consider the homogeneous component of $\prod_{e\in E}L_e$
of total degree $|S|$ in the variables $\{x_f\}_{f\in N(S)}$. Each $e\in S$ contributes exactly degree 1, so the remaining edges should contribute degree 0. Thus the component is
\[
  Q=\prod_{e\in S}L_e
    \prod_{e\notin S}\left.L_e\right|_{x_f=0\, (f\in N(S))}.
\]
Apply Theorem~\ref{thm:one-less} to $Q$ with $p_e=1$ and
$c_e=2|E|$ for $e\in N(S)$ and $c_e=2$ otherwise.
Indeed, it suffices to check that for every $T\subseteq E\setminus S$,
\[
  |N(T)\setminus N(S)|=|N(S\cup T)|-|N(S)|\geq |T|,
\]
which follows from the choice of $S$.
Since $S$ is a matching, each $x_e$ with $e\in N(S)$ occurs
in at most two factors of $Q$. Thus $Q$, and hence
$\prod_{e\in E}L_e$, has a monomial with nonzero coefficient
and all exponents at most two.
Applying Theorem~\ref{thm:cn} to
$\prod_{e=uv\in E}(L_e+b_u-b_v)$ completes the proof of Theorem~\ref{cor:list-123}.

\subsection{Proof of the List-Avoiding Orientation Conjecture}\label{subsec:list-orientation}

Starting with $D$, reverse each edge $e$ for which $x_e=1$ and
retain its direction if $x_e=0$. The new outdegree of $v$ is
$d_D^+(v)+L_v(x)$, where
\[
  L_v(x)=\sum_{e\colon u\to v}x_e-\sum_{e\colon v\to u}x_e.
\]
If all lists are empty, take $D'=D$. Otherwise, denote $p_v=|F(v)|$
for each vertex with a nonempty list. For any nonempty set $S$ of
such vertices, $N(S)$ contains every edge with tail in $S$. Hence
\[
  |N(S)|\geq\sum_{v\in S}d_D^+(v)
          \geq\sum_{v\in S}(p_v+1)-1.
\]
Applying Proposition~\ref{prop:list-choice} with $X_e=\{0,1\}$ and forbidden
sets $\{a-d_D^+(v):a\in F(v)\}$ gives the desired orientation for Theorem \ref{cor:list-orientation}.

\section{Concluding remarks}\label{sec:concluding}

The permanent conjecture of Kahn and Tarsi was posed over arbitrary
fields~\cite[Conjecture~A2]{Yu}. The $p\times 2p$ all-ones matrix
shows that Theorem~\ref{thm:permanent} fails in every positive
characteristic $p$. For a partial extension of
Theorem~\ref{thm:coefficient} to positive characteristic, see
Pullagurla~\cite{Pullagurla}.

Let $A_1,\ldots,A_t$ be invertible $n\times n$ matrices, and let
$L_1,\ldots,L_n$ be the linear forms corresponding to the rows of
$[A_1~\cdots~A_t]$. Since $|N(S)|\geq t|S|$ for every set $S$ of
rows, in characteristic zero Theorem~\ref{thm:coefficient} gives
a nonzero squarefree coefficient in $\prod_{i=1}^n L_i^{t-1}$ for
every $t\geq2$. In positive characteristic, Yu~\cite[Conjecture~A4.1]{Yu}
gave the following formulation of a conjecture of Alon, Linial and
Meshulam~\cite{ALM}.

\begin{conjecture}\label{conj:positive-characteristic}
Let $p$ be an odd prime and $2\leq t\leq p$. If $A_1,\ldots,A_t$
are invertible $n\times n$ matrices over a field of characteristic $p$,
then $\prod_{i=1}^n L_i^{t-1}$ has a nonzero squarefree coefficient.
\end{conjecture}

Taking $t=2$ and $A_1=A_2$ gives the permanent conjecture of Kahn
and Tarsi in odd characteristic. This special case is known in
characteristic three~\cite{Kirkup}. As observed by Yu~\cite{Yu},
the case $t=p$ implies all the other cases over the same field.
Over $\mathbb F_p$, the case $t=p$ is equivalent to the original
conjecture of Alon, Linial and Meshulam~\cite[Conjecture~4.3]{ALM}.

A related problem is the Additive Basis Conjecture of Jaeger,
Linial, Payan and Tarsi~\cite{JLPT,ALM}. They conjectured that
for every prime $p$ there is a constant $C(p)$,
independent of $n$, such that the multiset union of any $C(p)$ bases
of $\mathbb F_p^n$ is an \emph{additive basis}, that is, every vector
in $\mathbb F_p^n$ is the sum of some submultiset.

Alon, Linial and Meshulam~\cite{ALM} showed that $O_p(\log n)$ bases
suffice. Yu~\cite{YuThree} proved that four bases suffice for $p=3$.
Very recently, Keevash~\cite{Keevash} and Zhou~\cite{Zhou}
each proved that $2(p-1)$ bases suffice for every prime $p$,
settling the Additive Basis Conjecture. See also the
announcement of Lowen and Zhu~\cite{LowenZhu} and the note
by Claude~\cite{ClaudeBasis}.
As in Proposition~\ref{prop:list-choice}, one may even choose the
coefficient of each vector from a prescribed two-element subset of
$\mathbb F_p$~\cite[Corollary~1.5]{Keevash}.

Can one take $C(p)=p$ for every odd prime $p$? As observed by Alon,
Linial and Meshulam~\cite[pp.~204, 210]{ALM}, this would be best
possible and would follow from Conjecture~\ref{conj:positive-characteristic}
with $t=p$ over $\mathbb F_p$.

\bibliographystyle{abbrv}
\bibliography{ref}

@misc{Davis,
  author       = {Cinna Davis},
  title        = {A logarithmic period for the {Saxton}--{Yu} permanent conjecture},
  howpublished = {Online manuscript, \href{https://itsdavis.com/}{\mbox{itsdavis.com}}},
  month        = {14 December},
  year         = {2026},
  note         = {Written argument by {OpenAI Codex}.
                  \href{https://itsdavis.com/solved-conjectures/results/saxton-yu/}{Overview},
                  \href{https://itsdavis.com/solved-conjectures/results/saxton-yu/proof/}{proof},
                  \href{https://github.com/1337isnot1337/solved-conjectures/blob/main/results/saxton-yu/PROOF.md}{GitHub repository}},
  url          = {https://itsdavis.com/solved-conjectures/results/saxton-yu/},
  urldate      = {2026-12-17}
}

@article{DeVos,
  author  = {Matt DeVos},
  title   = {Matrix choosability},
  journal = {J. Combin. Theory Ser. A},
  volume  = {90},
  number  = {1},
  pages   = {197--209},
  year    = {2000},
  doi     = {10.1006/jcta.1999.3026}
}

@article{Hall,
  author  = {Philip Hall},
  title   = {On representatives of subsets},
  journal = {J. London Math. Soc.},
  volume  = {10},
  number  = {1},
  pages   = {26--30},
  year    = {1935},
  doi     = {10.1112/jlms/s1-10.37.26}
}

@article{Khare,
  author  = {Apoorva Khare},
  title   = {Vector spaces as unions of proper subspaces},
  journal = {Linear Algebra Appl.},
  volume  = {431},
  number  = {9},
  pages   = {1681--1686},
  year    = {2009},
  doi     = {10.1016/j.laa.2009.06.001}
}

@article{Saxton,
  author  = {David Saxton},
  title   = {Essential positive covers of the cube},
  journal = {J. Combin. Theory Ser. A},
  volume  = {120},
  number  = {5},
  pages   = {971--975},
  year    = {2013},
  doi     = {10.1016/j.jcta.2013.02.002}
}

@article{Xin,
  author  = {Guoce Xin},
  title   = {A fast algorithm for {MacMahon}'s partition analysis},
  journal = {Electron. J. Combin.},
  volume  = {11},
  number  = {1},
  pages   = {R58},
  year    = {2004},
  doi     = {10.37236/1811}
}

@misc{Yu,
  author       = {Yang Yu},
  title        = {The permanent rank of a matrix ({Part Two})},
  howpublished = {\href{https://doi.org/10.20944/preprints202603.0035.v1}{Preprints.org, 202603.0035.v1}},
  year         = {2026},
  doi          = {10.20944/preprints202603.0035.v1},
  url          = {https://www.preprints.org/manuscript/202603.0035/v1}
}

@article{ESV,
  author  = {H{\'e}l{\`e}ne Esnault and Vadim Schechtman and Eckart Viehweg},
  title   = {Cohomology of local systems on the complement of hyperplanes},
  journal = {Invent. Math.},
  volume  = {109},
  number  = {3},
  pages   = {557--561},
  year    = {1992},
  doi     = {10.1007/BF01232040}
}

@misc{Stacks,
  author       = {{The Stacks Project Authors}},
  title        = {The {Stacks} project},
  howpublished = {\href{https://stacks.math.columbia.edu/tag/062F}{Tag 062F}},
  year         = {2026},
  url          = {https://stacks.math.columbia.edu/tag/062F}
}

@article{Varchenko,
  author  = {Alexander Varchenko},
  title   = {Critical set of the master function and characteristic
             variety of the associated {Gauss--Manin} differential equations},
  journal = {Arnold Math. J.},
  volume  = {1},
  number  = {3},
  pages   = {253--282},
  year    = {2015},
  doi     = {10.1007/s40598-015-0020-8}
}

@article{Akbari,
  author  = {S. Akbari and M. Dalirrooyfard and K. Ehsani and K. Ozeki and R. Sherkati},
  title   = {Orientations of graphs avoiding given lists on out-degrees},
  journal = {J. Graph Theory},
  volume  = {93},
  number  = {4},
  pages   = {483--502},
  year    = {2020},
  doi     = {10.1002/jgt.22498}
}

@article{Alon,
  author  = {Noga Alon},
  title   = {Combinatorial {Nullstellensatz}},
  journal = {Combin. Probab. Comput.},
  volume  = {8},
  number  = {1--2},
  pages   = {7--29},
  year    = {1999},
  doi     = {10.1017/S0963548398003411}
}

@article{BGN,
  author  = {Tomasz Bartnicki and Jaros{\l}aw Grytczuk and Stanis{\l}aw Niwczyk},
  title   = {Weight choosability of graphs},
  journal = {J. Graph Theory},
  volume  = {60},
  number  = {3},
  pages   = {242--256},
  year    = {2009},
  doi     = {10.1002/jgt.20354}
}

@article{Bradshaw,
  author  = {Peter Bradshaw and Yaobin Chen and Hao Ma and Bojan Mohar and Hehui Wu},
  title   = {List-avoiding orientations},
  journal = {Combinatorica},
  volume  = {44},
  pages   = {1091--1113},
  year    = {2024},
  doi     = {10.1007/s00493-024-00109-z}
}

@misc{DengZhu,
  author       = {Chenglong Deng and Xuding Zhu},
  title        = {List-avoiding orientation of graphs and spanning {Alon}--{Tarsi} subdigraphs},
  howpublished = {\href{https://arxiv.org/abs/2611.40501}{arXiv:2611.40501}},
  year         = {2026},
  eprint       = {2611.40501},
  archivePrefix = {arXiv},
  primaryClass = {math.CO}
}

@article{Keusch,
  author  = {Ralph Keusch},
  title   = {A solution to the 1-2-3 conjecture},
  journal = {J. Combin. Theory Ser. B},
  volume  = {166},
  pages   = {183--202},
  year    = {2024},
  doi     = {10.1016/j.jctb.2024.01.002}
}

@article{WongZhu,
  author  = {Tsai-Lien Wong and Xuding Zhu},
  title   = {Total weight choosability of graphs},
  journal = {J. Graph Theory},
  volume  = {66},
  number  = {3},
  pages   = {198--212},
  year    = {2011},
  doi     = {10.1002/jgt.20500}
}

@article{KLT,
  author  = {Micha{\l} Karo{\'n}ski and Tomasz {\L}uczak and Andrew Thomason},
  title   = {Edge weights and vertex colours},
  journal = {J. Combin. Theory Ser. B},
  volume  = {91},
  number  = {1},
  pages   = {151--157},
  year    = {2004},
  doi     = {10.1016/j.jctb.2003.12.001}
}

@article{ALM,
  author  = {Noga Alon and Nathan Linial and Roy Meshulam},
  title   = {Additive bases of vector spaces over prime fields},
  journal = {J. Combin. Theory Ser. A},
  volume  = {57},
  number  = {2},
  pages   = {203--210},
  year    = {1991},
  doi     = {10.1016/0097-3165(91)90045-I}
}

@article{JLPT,
  author  = {Fran{\c c}ois Jaeger and Nathan Linial and Charles Payan and Michael Tarsi},
  title   = {Group connectivity of graphs---A nonhomogeneous analogue of nowhere-zero flow properties},
  journal = {J. Combin. Theory Ser. B},
  volume  = {56},
  number  = {2},
  pages   = {165--182},
  year    = {1992},
  doi     = {10.1016/0095-8956(92)90016-Q}
}

@article{Kirkup,
  author  = {George A. Kirkup},
  title   = {Minimal primes over permanental ideals},
  journal = {Trans. Amer. Math. Soc.},
  volume  = {360},
  number  = {7},
  pages   = {3751--3770},
  year    = {2008},
  doi     = {10.1090/S0002-9947-08-04340-7}
}

@misc{YuThree,
  author        = {Yang Yu},
  title         = {The permanent rank of a matrix ({Part Three}): Note on the additive basis conjecture},
  howpublished  = {\href{https://arxiv.org/abs/2510.01300v2}{arXiv:2510.01300v2}},
  year          = {2026},
  eprint        = {2510.01300},
  archivePrefix = {arXiv},
  primaryClass  = {math.CO}
  }

@misc{Keevash,
  author        = {Peter Keevash},
  title         = {A proof of the additive basis conjecture},
  howpublished  = {\href{https://arxiv.org/abs/2612.28575}{arXiv:2612.28575}},
  year          = {2026},
  eprint        = {2612.28575},
  archivePrefix = {arXiv},
  primaryClass  = {math.CO}
}

@misc{Zhou,
  author       = {Ziyang Zhou},
  title        = {Additive bases in finite abelian {$p$}-groups via weighted {Koszul} complexes},
  howpublished = {\href{https://hexagonmath.org/2612.03157v2}{Hexagon:2612.03157v2}},
  year         = {2026},
  doi          = {10.5281/zenodo.25395958}
}

@misc{LowenZhu,
  author       = {Chayim Lowen and Daniel G. Zhu},
  title        = {The additive basis conjecture},
  howpublished = {Announcement, \href{https://hexagonmath.org/2612.03562v1}{Hexagon:2612.03562v1}},
  year         = {2026}
}

@misc{ClaudePermanent,
  author       = {{Claude}},
  title        = {Nonzero permanents and the {List 1-2-3 Conjecture}},
  howpublished = {Anthropic, \href{https://github.com/anthropics/crypto-notes/blob/main/notes/000214-list-1-2-3-conjecture/list-1-2-3-conjecture.pdf}{Note 000214}},
  month        = dec,
  year         = {2026},
  url          = {https://github.com/anthropics/crypto-notes/tree/main/notes/000214-list-1-2-3-conjecture}
}

@misc{ClaudeBasis,
  author       = {{Claude}},
  title        = {A proof of the additive basis conjecture},
  howpublished = {Anthropic, \href{https://github.com/anthropics/crypto-notes/blob/main/notes/000213-additive-basis-conjecture-proof/additive-basis-conjecture-proof.pdf}{Note 000213}},
  month        = dec,
  year         = {2026},
  url          = {https://github.com/anthropics/crypto-notes/tree/main/notes/000213-additive-basis-conjecture-proof}
}

@misc{Pullagurla,
  author       = {Aditya Reddy Pullagurla},
  title        = {Nonzero permanents in characteristic {$p$}: a sufficient condition for the {Wu}--{Yang} theorem, with a uniform proof of small cases of {Kahn}'s conjecture},
  howpublished = {\href{https://doi.org/10.5281/zenodo.25461795}{Zenodo, 10.5281/zenodo.25461795}},
  year         = {2026},
  doi          = {10.5281/zenodo.25461795}
}

@misc{KoutsoutisKoutsoutis,
  author        = {Alex Koutsoutis and Joseph Koutsoutis},
  title         = {Weak and strong edge weightings of hypergraphs
                   and the list 1-2-3 conjecture via {Saxton}'s
                   permanent conjecture},
  howpublished  = {\href{https://arxiv.org/abs/2612.32632}{arXiv:2612.32632}},
  year          = {2026},
  eprint        = {2612.32632},
  archivePrefix = {arXiv},
  primaryClass  = {math.CO}
}

\end{document}